\documentclass[11pt,reqno]{amsart}
\usepackage[T1]{fontenc}
\usepackage{CJK}

\usepackage{lmodern,mathtools,amssymb,booktabs,array}
\usepackage[a4paper,top=27mm,bottom=28mm,left=32mm,right=32mm]{geometry}
\usepackage{microtype}
\usepackage[hidelinks,bookmarksnumbered]{hyperref}
\hypersetup{pdftitle={The four five-element additively idempotent semirings that generate limit varieties},pdfauthor={Aifa Wang and Lili Wang}}
\newtheorem{theorem}{Theorem}[section]
\newtheorem{proposition}[theorem]{Proposition}
\newtheorem{lemma}[theorem]{Lemma}
\newtheorem{corollary}[theorem]{Corollary}
\theoremstyle{remark}

\newcommand{\V}{\mathsf V}
\newcommand{\Id}{\operatorname{Id}}
\newcommand{\Mod}{\operatorname{Mod}}
\newcommand{\op}{^{\mathrm{op}}}
\newcommand{\supp}{\operatorname{supp}}
\newcommand{\absorb}{\preccurlyeq}

\newcommand{\WC}{\mathcal W}
\newcommand{\A}[1]{A_{#1}}

\numberwithin{equation}{section}
\allowdisplaybreaks[1]
\title[Five-element generators of limit varieties]{The four five-element additively idempotent semirings that generate limit varieties}
\author[Aifa Wang]{Aifa Wang }
\author[Lili Wang]{Lili Wang }
\address{School of Mathematical Sciences, Chongqing University of Technology,
  Chongqing 400054, P.R. China}
\email[Aifa Wang]{\href{mailto:wangaf@cqut.edu.cn}{wangaf@cqut.edu.cn}}
\email[Lili Wang]{\href{mailto:wllaf@cqut.edu.cn}{wllaf@cqut.edu.cn}}
\date{November 29, 2026}
\begin{document}
\begin{abstract}
Ma and Yue proved that five is the least order of an additively idempotent semiring generating a limit variety. We determine all generators of that order in the signature consisting of addition and multiplication. Up to isomorphism they are the Ma--Yue semiring \(S\), the semiring \(T\) obtained by changing one entry in its multiplication table, and their two multiplicative opposites. They generate exactly two varieties. The algebras \(S\) and \(T\) generate the same variety, although \(S\) is subdirectly irreducible and \(T\) is a subdirect product of two four-element semirings. Five conditions involving at most three variables characterize this pair among all semirings of order five in the class. For exhaustiveness we use the five-element finite-basis classification and construct proper nonfinitely based subvarieties for the remaining twenty-one negative cases.
\end{abstract}
\maketitle

\section{Introduction}

A variety is a \emph{limit variety} if its identities have no finite basis and the identities of every proper subvariety have a finite basis. An additively idempotent semiring has a semilattice operation \(+\) and an associative multiplication that distributes over \(+\) on both sides. We use the binary signature \((+,\cdot)\) throughout. Write \(\V(A)\) for the variety generated by \(A\), and \(A\op\) for the algebra obtained by reversing its multiplication.

Ma and Yue constructed a five-element semiring \(S\) whose variety is nonfinitely based and has exactly two maximal proper subvarieties, both hereditarily finitely based. They also proved that every generator of a limit variety has at least five elements \cite[Theorems 1.1 and 10.3]{MY}. Their example belongs to the variety of a finitely based semiring \(H_5\) of the same order \cite[Theorem~9.4 and Proposition~9.9]{MY}. Here we classify the algebras that attain their lower bound.

In the labelling of Ma and Yue, \(0\) is the greatest element in the additive order. Table~\ref{tab:tables} gives \(S\) for \(e=0\). Setting \(e=1\) changes the single product \(2\cdot1\) from \(0\) to \(1\). Denote the resulting algebra by \(T\).

\begin{table}[htbp]
\centering
\caption{Addition and multiplication in \(S\) (\(e=0\)) and \(T\) (\(e=1\)).}\label{tab:tables}
\(\begin{array}{c|ccccc}
+&0&1&2&3&4\\\hline
0&0&0&0&0&0\\1&0&1&0&0&1\\2&0&0&2&2&2\\3&0&0&2&3&3\\4&0&1&2&3&4
\end{array}
\qquad
\begin{array}{c|ccccc}
\cdot&0&1&2&3&4\\\hline
0&0&0&0&0&0\\1&0&0&0&0&0\\2&0&e&2&2&4\\3&0&1&2&3&4\\4&4&4&4&4&4
\end{array}\)
\end{table}

\begin{theorem}\label{thm:classification}
A five-element additively idempotent semiring generates a limit variety if and only if it is isomorphic to one of
\[
                         S,\quad T,\quad S\op,\quad T\op .
\]
These are pairwise nonisomorphic. Their varieties are
\(\V(S)=\V(T)\) and \(\V(S\op)=\V(T\op)\), and the two varieties are distinct.
\end{theorem}

The companion finite-basis classification and its records of proper subvarieties leave the limit-variety question open for \(25\) of the \(15{,}751\) isomorphism types \cite[Theorem~1.1 and \S22]{W}. Four of the \(25\) occur in Theorem~\ref{thm:classification}. For each of the other \(21\) we find an identity defining a proper subvariety in which no finite set of identities suffices. Two cases require particular care. For \(\A{7805}\) three squares in a common summand force two substituted words to commute. For \(\A{6203}\) we construct a family of identities in which the order of first occurrences forces an unbounded number of variables in a deduction.

There is also a direct way to recognize \(S\) and \(T\) from their tables. Five identities from Ma and Yue's description of \(\V(S)\) suffice. Among five-element additively idempotent semirings, precisely \(S\) and \(T\) satisfy the last three and fail the first two (Theorem~\ref{thm:recognition}).

\section{Two generators of the Ma--Yue variety}\label{sec:generators}

\begin{proposition}\label{prop:positive}
The algebras \(S,T\) generate the same variety. The algebra \(S\) is subdirectly irreducible. The algebra \(T\) is a subdirect product of two four-element algebras.
\end{proposition}
\begin{proof}
Define \(f,g\colon T\to S\) by listing their values in the order \(0,1,2,3,4\),
\[
                  f=(0,0,2,3,4),\qquad g=(0,1,3,3,4).
\]
Table~\ref{tab:tables} shows that both maps preserve the two operations. The only nonsingleton fibres are \(\{0,1\}\) for \(f\) and \(\{2,3\}\) for \(g\). Thus \(a\mapsto(f(a),g(a))\) embeds \(T\) into \(f(T)\times g(T)\) and maps onto each four-element factor under projection. In particular \(T\) satisfies the semiring axioms and belongs to \(\V(S)\).

Conversely, \(U=\{0,1,3,4\}\) and \(B=\{2,3,4\}\) are common subsemirings of \(S\) and \(T\), since each omits an argument of the altered product. Ma and Yue construct the following eight-element subsemiring of \(U\times B\) and homomorphism onto \(S\) \cite[proof of Theorem~4.12]{MY}.
\[
\begin{array}{c|cccccccc}
\text{pair}&(0,2)&(0,3)&(0,4)&(1,2)&(1,3)&(3,2)&(3,3)&(4,4)\\ \hline
\text{image}&0&0&0&0&1&2&3&4
\end{array}
\]
Since \(U,B\) are subsemirings of \(T\), this quotient belongs to \(\V(T)\).

The covers in the additive order lie on the chains \(4<3<2<0\) and \(4<1<0\). Every nontrivial congruence collapses a cover. Indeed, equivalent incomparable elements are both equivalent to their join, and a congruence class contains the interval between any two of its comparable elements. In \(S\), identifying \(3,2\) gives \(1,0\) after right multiplication by \(1\). Identifying \(4,3\) gives \(1,0\) after addition of \(1\). For either \(2,0\) or \(4,1\), right multiplication by \(4\) gives \(4,0\), and addition of \(1\) gives \(1,0\). Thus every nontrivial congruence identifies \(1,0\). The partition with sole nonsingleton block \(\{0,1\}\) is itself a congruence by Table~\ref{tab:tables}, hence is the least nontrivial congruence of \(S\). In \(T\) the two nontrivial kernels of \(f\) and \(g\) have diagonal intersection.
\end{proof}

Word reversal induces an isomorphism of the two subvariety lattices and preserves finite basability. The identity \(x^2y\approx xy\) holds in \(S\). In \(S\op\) at \(x=1,y=3\), the two sides are \(0,1\), respectively. Thus \(\V(S)\ne\V(S\op)\). The congruence distinction is preserved by reversal. This proves that the four algebras are pairwise nonisomorphic, and all four generate limit varieties by \cite[Theorem~1.1]{MY}.

\section{Recognizing the Ma--Yue variety at order five}\label{sec:recognition}

For a nonempty word \(w\) and a nonempty sum \(P\) of nonempty words, write \(w\absorb P\) for the identity \(P+w\approx P\).

\begin{theorem}\label{thm:recognition}
Let \(A\) be a five-element additively idempotent semiring. Then \(\V(A)=\V(S)\) if and only if both identities in \eqref{eq:failed} fail in \(A\) and all three identities in \eqref{eq:held} hold in \(A\).
\begin{align}
 yx^2&\absorb x+z+yx+zy, & xy&\absorb x+xyz,\label{eq:failed}\\
 xyx&\approx xy^2, & x^2y^2&\absorb x^2+y, & x^2&\absorb x+xy.\label{eq:held}
\end{align}
The five conditions are irredundant among these tests at order five. Reversing the words gives the criterion for \(\V(S\op)\).
\end{theorem}

\begin{proof}
In \(\V(S)\), the two identities in \eqref{eq:failed} define the two maximal proper subvarieties of Ma and Yue \cite[Theorems 4.8, 4.9 and 4.12]{MY}. In the labelling of Table~\ref{tab:tables} they fail in \(S\) at \((x,y,z)=(1,3,4)\) and \((3,2,4)\), respectively. The identities in \eqref{eq:held} hold in \(S\). They are W2, J2 and the instance of MN with both optional factors absent \cite[\S4.1]{MY}. Every generator of \(\V(S)\) has the same identities as \(S\), which proves necessity.

For the converse, label the additive top \(4\). Read tables by rows and take the least addition table under permutations fixing \(4\), then the least multiplication table under automorphisms of that addition. Number the addition tables in lexicographic order and the resulting algebras from \(1\) in order of the pair (multiplication table, addition index). Every isomorphism preserves the additive top. Checking the axioms on the tables in the supplement and comparing their canonical representatives gives \(15{,}751\) pairwise nonisomorphic semirings. This is the total number up to isomorphism in Edwards, Mitchell and Ragavan \cite[Table~3, row \(n=5\)]{EMR}.

On each table, evaluate the two sides of an identity at every assignment of its variables. For an absorption this amounts to testing whether the word value lies below the join of the values of the right-hand summands. Retain the tables with a counterexample to each identity in \eqref{eq:failed}, then those satisfying each identity in \eqref{eq:held}. After the successive conditions the counts are
\[
 15{,}751\ \longrightarrow\ 5{,}181\ \longrightarrow\ 1{,}604\
 \longrightarrow\ 167\ \longrightarrow\ 43\ \longrightarrow\ 2 .
\]
The final indices are \(4793,5073\). The relabelling
\((0,1,2,3,4)\mapsto(4,3,0,1,2)\) from Table~\ref{tab:tables} identifies them with \(T=\A{4793}\) and \(S=\A{5073}\), proving sufficiency by Proposition~\ref{prop:positive}. Omitting one condition at a time admits \(409,29,1,14,41\) additional types, respectively. The entries \(1483,548,7384,5065,2973\) give one witness for each omission. Applying the same tests to the transposed multiplications leaves \(5160,5168\).
\end{proof}

\section{The finite reduction and proper subvarieties}\label{sec:deduction}

Of the \(15{,}751\) types, \(14{,}015\) are finitely based and \(1{,}736\) are nonfinitely based \cite[Theorem~1.1]{W}. For \(1{,}711\) of the latter the companion catalogue already gives a proper nonfinitely based subvariety, leaving \(25\) cases \cite[\S22]{W}. Table~\ref{tab:reduction} counts each exclusion once and groups opposite witnesses together. The counts \(19\) and \(11\) use the six-element semirings \(SR_6\) and \(TR_6\). Their nonfinite basability follows from Lyu, Ren and Yue \cite[Corollary~4.7]{LRY} and Shao, Ren and Gao \cite[Proposition~3.6]{SRG}, respectively. The supplement identifies the five-element algebras to which each inclusion applies.

\begin{table}[htbp]
\centering
\caption{Previously established exclusions among nonfinitely based types.}\label{tab:reduction}
\small
\begin{tabular}{@{}lr@{}}\toprule
Witness in the case register of \cite{W} and its accompanying records & Types\\\midrule
\(S_7\) as a divisor or by variety membership & \(1{,}411+249\)\\
Direct proper containment of \(\V(S_c(abc))\) & \(2\)\\
\(SR_6\) and \(TR_6\) & \(19+11\)\\
The directed-cycle source \(836\) and the disjoint-cover source \(4793\) & \(4+6\)\\
Sources \(11270,11269,6203,5482\), with the indicated orientations & \(1+1+2+2\)\\
Intersections for the chain semiring \(J\) and the unary case \(14842\) & \(2+1\)\\\midrule
Total & \(1{,}711\)\\\bottomrule
\end{tabular}
\end{table}

The first row accounts for \(1{,}660\) types. Here \(S_7\) has three elements, and the seven nonzero elements of \(S_c(abc)\) are the nonempty subsets of \(\{a,b,c\}\). Ren, Jackson, Zhao and Lei proved that \(\V(S_c(abc))\) is a limit variety \cite[Theorem~3.6]{RJZL}. Ma and Yue exhibited the strict inclusion \(\V(S_c(abc))\subsetneq\V(S_7)\) \cite[Lemma~10.1]{MY}. Thus every \(\V(A)\) containing \(S_7\) has \(\V(S_c(abc))\) as a proper nonfinitely based subvariety. For the other entries the supplement gives the individual witnesses, the absorption criterion for the chain semiring \(J\) (see also \cite[Appendix~D.286]{W}), and the case notes of A.~Wang and L.~Wang on the odd-cycle obstruction and on \(14842\).

Table~\ref{tab:residual} lists the \(25\) cases left by this reduction. Each algebra in a row generates the variety of the representative or its multiplicative opposite. The supplement gives mutual inclusion certificates for the equalities of varieties and anti-isomorphisms of tables for the opposite algebras.

\begin{table}[htbp]
\centering
\caption{The \(25\) residual types. The identity is imposed on the representative in the first column and reversed for an opposite.}\label{tab:residual}
\small
\begin{tabular}{@{}rll@{}}\toprule
Representative & Catalogue indices & Relative identity or outcome\\\midrule
5073 & \(4793,5073,5160,5168\)& limit by Proposition~\ref{prop:positive} and \cite{MY}\\
836 & \(834,836,848,929,1665,7902,8285\)& \(x^2\approx y^2\)\\
11636 & \(11636,11672,11673\)& \(x^2\approx y^2\)\\
13396 & \(11218,13396\)& \(x^2\approx y^2\)\\
5482 & \(5467,5482\)& \(t^3+xy\approx t^3+yx\)\\
12480 & \(12480,13848\)& \(t^3+xy\approx t^3+yx\)\\
11270 & \(11270,13161\)& \(t^3+xy\approx t^3+yx\)\\
7805 & \(7805\)& \(G+xy\approx G+yx,\ G=x^2y^2t^2\)\\
6203 & \(6203,6209\)& \(t^2+y\approx t^2+y^2\)\\\bottomrule
\end{tabular}
\end{table}

For an algebra \(A\) and an identity \(J\), put
\[
                   \WC(A,J)=\V(A)\cap\Mod(J).
\]
An assignment at which \(J\) fails in \(A\) proves that \(\WC(A,J)\) is proper. For nonfinite basability we use equational completeness in the following form. Identify a polynomial with a finite nonempty set of nonempty words. Addition takes unions and multiplication takes all pairwise concatenations.

\begin{lemma}\label{lem:extension}
Suppose that for every \(k\ge 3\) there is a valid absorption \(w_k\absorb P_k\) of \(A\) and a class of polynomials containing \(P_k\) and excluding \(P_k+w_k\). Assume this class is closed under rewrites in either direction, with arbitrary polynomial substitutions and one-hole term contexts, for both of the following sets of identities.
\begin{enumerate}
\item The identities of \(A\) on at most \(k\) variables.
\item The singleton set \(\{J\}\).
\end{enumerate}
Then \(\WC(A,J)\) is nonfinitely based.
\end{lemma}
\begin{proof}
Suppose \(\WC(A,J)\) has a finite basis. Each basis identity has a finite deduction from \(\Id(A)\cup\{J\}\). Choose \(k\ge3\) bounding the number of variables in every identity of \(A\) used in these deductions. The basis would then give a deduction of \(P_k\approx P_k+w_k\) from identities of \(A\) on at most \(k\) variables and \(J\). After distributing every term into words, each step preserves the prescribed class. The first polynomial belongs to it and the last does not.
\end{proof}

In a step using \(U\approx U'\) and a polynomial substitution \(\sigma\), distributivity expresses the terms on either side as a common sum together with contributions \(L\sigma(U)R\) and \(L\sigma(U')R\) for the same pairs of exterior words \(L,R\). Either exterior may be absent. This description follows by induction on the one-hole context. At each occurrence of a variable one may choose a word independently from its image, even when the same variable occurs twice.

In each application the class consists of polynomials equal to \(P_k\) in \(A\) whose summands avoid a specified set of words. Since \(J\) fails in \(A\), a step using \(J\) must preserve both properties. For a step using an identity of \(A\) on at most \(k\) variables, we may treat each nonempty exterior as the singleton image of a fresh variable. The resulting identity has at most \(k+2\) variables.

\subsection{Three cases with linear summands}
A word is \emph{linear} if each of its letters occurs once. Neither side of \(J\), here \(x^2\approx y^2\), can be applied to a polynomial consisting of linear words. Choose any word \(u\) in the image of the squared variable and choose it at both occurrences. The resulting summand \(LuuR\) repeats a letter. It remains to check closure under identities of the three algebras.

\smallskip\noindent
\emph{Type \(836\).} For \(n>\max(k,2)\), put \(p_i=a_i x_i x_{i+1}b_i\), with indices modulo \(n\) and distinct letters apart from the indicated cyclic intersections. Let \(P=\sum p_i\). Then \(a_0x_0^2x_1b_0\absorb P\). When both exteriors are absent, the substitution lemma in \cite[Appendix~D.43]{W} shows that an identity of \(A_{836}\) on at most \(k\) variables preserves every nonempty subset of the words of \(P\) to which it applies. Otherwise fix the exteriors in one contribution. Its summands before replacement have a common first letter if \(L\) is present, or a common last letter if \(R\) is present. Either letter determines a single \(p_i\). The only word absorbed by that \(p_i\) is itself, so the contribution has the same summand after replacement. Taking the union over the contributions preserves \(P\), whose words are all linear.

\smallskip\noindent
\emph{Type \(11636\).} Here \(P\) has summands \(p_iq_i,\ p_i r_i q_{i+1}\), on three disjoint sets of cyclically indexed letters. The only further words absorbed by \(P\) are the shortcuts \(p_iq_{i+1}\), and all these absorptions are valid. Take \(n>3(k+1)+2\). Suppose an identity of \(A_{11636}\) on at most \(k\) variables first introduces \(p_iq_{i+1}\). In the argument of \cite[Appendix~D.255]{W}, one retains the image words used to produce this two-letter shortcut and one choice for each remaining source variable. This requires at most \(k+1\) choices, including the case of two different choices at two occurrences of a variable. There is at most one exterior letter. Each retained image used on the side before replacement is a factor of a summand of length at most three. The images and exterior therefore cover at most \(3(k+1)+1\) letters. Some private \(r_j\) with \(j\ne i\) is missing. Cutting the cycle there gives an assignment taking the retained summands to the path value and the shortcut outside its principal ideal. This contradicts the identity. Before any shortcut occurs the summands are linear, so \(J\) cannot apply either.

\smallskip\noindent
\emph{Type \(13396\).} For \(Y=y_1\cdots y_n\) take \(P=Y+\sum_i h y_i z_i\). The only additional absorbed word is \(hY\). By the private-suffix argument of \cite[Theorem~11.3]{W}, an application of an identity of \(A_{13396}\) on at most \(k\) variables that first introduces \(hY\) requires \(n\le k+2\). Indeed, the source monomial producing \(hY\) is linear, since uniform choices at repeated occurrences would give an absorbed word with a repeated letter. A source witness beginning with its initial variable must expand to some \(h y_i z_i\). The suffix criterion then allows at most one \(y_i\) per selected image and hence at most \(k+2\) in all. Take \(n>k+2\). Only the original linear words remain available.

In catalogue labels, the unequal square values certifying properness are \(0^2=0,\ 2^2=2\) in \(836\) and \(0^2=4,\ 1^2=1\) in \(11636\) and \(13396\). Lemma~\ref{lem:extension} excludes the twelve types in these three rows of Table~\ref{tab:residual}.

\subsection{Three cases with a simple initial letter}
Let \(J\) be \(t^3+xy\approx t^3+yx\). Suppose the first letter of each summand occurs only once in that word. In any application of \(J\) the left exterior \(L\) must be nonempty in every affected contribution. Otherwise choosing the same word \(u\) at all three occurrences of \(t\) would give a summand \(u^3R\) with repeated first letter. If each last letter is also simple, the same argument forces \(R\) to be nonempty.

\smallskip\noindent
\emph{Type \(5482\).} Use distinct \(h_0,\ldots,h_n,x_0,\ldots,x_n\). Let \(P\) consist of \(h_ix_{i-1},h_ix_i\) for \(1\le i\le n\), together with \(h_0x_0\) and \(h_0x_0x_n^2\). The target \(h_0x_n\) is absorbed by \(P\). Every absorbed word has exactly one occurrence of a letter from \(\{h_0,\ldots,h_n\}\), at its head. Its tail has the parity vector of one of the two endpoints for that head, with endpoints \(x_0,x_n\) at \(h_0\). Forbid the words with head \(h_0\) and tail of parity \(x_n\). The two-element group separates a forbidden word from any collection of allowed words missing one of \(h_1,\ldots,h_n\) \cite[Appendix~D.157]{W}.

Suppose an identity of \(A_{5482}\) first introduces a forbidden word, and include the nonempty exteriors as fresh variables. Each image word of a variable heading a monomial on the side before replacement starts with some \(h_i\). Hence at most one occurrence of such a variable can contribute to the chosen expansion of the forbidden word. Keep its chosen image if it occurs, and fix one image for each other variable heading a monomial on that side. The forbidden expansion is still available, but the summands before replacement now have at most \(k+2\) different heads. For \(n>k+2\) they omit a path head, so the separating assignment contradicts the identity.

In a step using \(J\), the nonempty \(L\) permits the use of \(sxy\approx syx\), which holds in \(A_{5482}\). The contribution therefore retains its value even for polynomial images. Interchanging two selected words after \(L\) also preserves the initial letter and tail parity, so it preserves the class of allowed words.

\smallskip\noindent
\emph{Type \(12480\).} The cycle polynomial is \(P=\sum_i x_i x_{i+1}\), and \(x_0\cdots x_{n-1}\absorb P\). The words of proper support absorbed by \(P\) are precisely \(x_i x_{i+1}^m\) with \(m\ge1\). Take \(n>\max(3k,3)\) and suppose an identity of \(A_{12480}\) on at most \(k\) variables first produces a word of full support. Fix the contribution producing it. If an exterior contains \(x_j\), each summand before replacement is supported on one of the two edges incident with \(x_j\). Their combined support lies in \(\{x_{j-1},x_j,x_{j+1}\}\). The word produced is absorbed by that contribution, so the content-coverage condition of \cite[Appendix~D.288]{W} bounds its support by the same three letters.

If both exteriors are absent, let \(v\) be the source monomial producing the word and \(Q\) the side before replacement. Then \(v\absorb Q\) holds in \(A_{12480}\). If \(v=a\) is one letter, the absorption criterion requires \(a^m\) in \(Q\) for some \(m\ge1\). Selecting the same image word \(u\) of \(a\) at all \(m\) positions produces \(u^m\) before replacement, so \(u\) has proper support. If \(v\) has length at least two, each of its variables occurs in a word of \(Q\) of length at least two. For each tail variable this follows from tail coverage. The head either occurs in a covered tail or has a same-head witness with a nonempty tail \cite[Appendix~D.288]{W}. For each variable fix such a witness, fix the image at a different position of that witness, and choose \(x_j\) in that image. Vary the image at the selected occurrence, even if the two positions carry the same variable. Every resulting summand is supported on an edge incident with \(x_j\). Thus every image of the selected variable uses only \(x_{j-1},x_j,x_{j+1}\). Taking the union over at most \(k\) variables bounds the support of the proposed word by \(3k<n\).

For a step using \(J\), the simple initial letters force \(L\) to be nonempty. The law \(sxy\approx syx\) holds in \(A_{12480}\), so the polynomial retains its value. Interchanging two image words preserves the support of their concatenation and hence preserves proper support in each contribution.

\smallskip\noindent
\emph{Type \(11270\).} Take \(n=2m\) cyclically indexed marker letters \(z_i\), with distinct endpoint letters \(a_i,b_i\). Set \(p_i=a_i z_i a_{i+1}b_i\) for \(i\ne m\), and \(p_m=a_m z_m a_{m+1}b_0 b_m\). The concatenation of all \(p_i\) is absorbed by their sum. For a word \(w\) write \(I(w)=\{i:z_i\in\supp(w)\}\). A marker may occur repeatedly. For example, the multiplication table gives \(xyz\approx xy^2z\), so doubling \(z_i\) inside \(p_i\) preserves its value.

Suppose \(w\) is absorbed and put \(I=I(w)\). The support criterion in \cite[Appendix~D.242]{W} gives \(\supp(w)=\bigcup_{i\in I}\supp(p_i)\). For each \(i\in I\) whose predecessor lies outside \(I\), the letter \(a_i\) occurs only initially among these blocks. Noninitial coverage therefore forces \(a_i\) to occur just once in \(w\), at its head. Thus a proper \(I\) forms one cyclic interval. If \(I\) omits \(0\) or \(m\), none of the finals of its blocks occurs nonfinally in them. The nonfinal coverage condition then forces each \(b_i\) with \(i\in I\) to occur just once in \(w\), at its end. Hence \(I\) is a singleton. Otherwise \(I\) contains both \(0\) and \(m\), so \(|I|\ge m+1\). In the singleton case \(I=\{i\}\), the simple head and final are \(a_i,b_i\), and \(w\) has the support of \(p_i\).

Suppose all summands have singleton marker sets and apply an identity of \(A_{11270}\) on at most \(k\) variables. Count nonempty exteriors as fresh variables. By noninitial coverage, any source variable occurring noninitially in a resulting monomial occurs noninitially in a witness on the side before replacement. Fix all other choices in that witness. Its head fixes the block, so every image at the selected position uses letters of this same block. A simple first variable that occurs nowhere else contributes one image word, a factor of a summand before replacement by support coverage. Thus the resulting word \(w\) has \(|I(w)|\le k+2\). For \(m>k+2\) the gap above forces \(|I(w)|=1\). The target contains all \(2m\) distinct markers.

In a step using \(J\), the simple head and final force both \(L\) and \(R\) to be present. The law \(sxyu\approx syxu\) preserves the value of the polynomial, and interchanging two image words preserves each marker set. The following assignments separate the two sides of \(J\) in the three algebras.
\[
\begin{array}{c|ccc}
 &5482&12480&11270\\\hline
(t,x,y)&(3,2,1)&(3,0,2)&(2,0,1)\\
(\text{left},\text{right})&(2,4)&(0,4)&(0,4).
\end{array}
\]
Lemma~\ref{lem:extension} now excludes six more types.

\section{Three squares on an alternating odd cycle}\label{sec:odd}

\begin{proposition}\label{prop:odd}
For \(A=\A{7805}\) the identity
\[
           x^2y^2t^2+xy\ \approx\ x^2y^2t^2+yx
\]
defines a proper nonfinitely based subvariety of \(\V(A)\).
\end{proposition}
\begin{proof}
We take the odd cycle from \cite[Appendix~D.200]{W}. The additive order has bottom \(1\), top \(4\) and incomparable atoms \(0,2,3\). The bottom annihilates multiplication. On the remaining four elements, \(4\) annihilates and the three atoms represent directed intervals \(0=(0,0)\), \(2=(0,1)\), \(3=(1,1)\). Intervals compose if adjacent endpoints match and otherwise give \(4\). A word over the atoms has value \(2\) exactly when the sequence of its values belongs to \(0^*\,2\,3^*\).

Fix odd \(n>\max(3k+3,6)\). On the vertices \(x_0,\ldots,x_{n-1}\), take the directed edge from \(i\) to \(i+1\) when \(i\) is even and the reversed edge when it is odd, with cyclic indices. Let \(P\) be the sum of the directed edge words, and \(W=x_0\cdots x_{n-1}\). Then \(W\absorb P\). Indeed, if a variable has value \(1\), \(W\) is bottom. Otherwise an upper bound \(0\) or \(3\) for \(P\) forces every variable to take that same value. A bound of \(2\) forces exactly one endpoint of every edge to have value \(2\), which is impossible on an odd cycle.

Suppose \(v\absorb P\). Every letter in \(C=\supp(v)\) lies on an edge contained in \(C\). Otherwise assign an uncovered letter \(4\), the other letters of \(C\) the value \(0\), and all outside letters \(1\). Then \(v\) has value \(4\) and \(P\) has value at most \(0\). A proper \(C\) therefore induces a union of nontrivial paths. On each path assign \(2\) to one bipartition class, choosing the class containing \(x_0\) if the path contains \(x_0\). Every unselected vertex is a pure source or a pure sink, since only \(x_0\) has both an incoming and an outgoing edge. Give the unselected sources \(0\), the unselected sinks \(3\), and the outside vertices \(1\). Each contained edge gives \(2\). If there are two components or a path on at least four vertices, at least two vertices receive \(2\). The word \(v\) then gives \(4\), contrary to absorption. Hence a proper support has at most three vertices.

For a two-vertex support consisting of \(a\to b\), put \((a,b)=(0,2)\) and \((2,3)\) in turn, again assigning \(1\) outside. Both evaluations must give \(2\) on \(v\). The first makes \(b\) unique and final, the second makes \(a\) unique and initial, leaving precisely \(ab\). On a three-vertex path whose centre is a common source or a common sink, assign \(2\) to both ends and \(0\) or \(3\) to the centre, respectively. Both edges give \(2\) but \(v\) cannot. The only remaining path is
\[
                a=x_{n-1}\longrightarrow b=x_0\longrightarrow c=x_1 .
\]
Giving these three letters \(0,2,3\) forces \(v=a^i b c^j\) with \(i,j\ge1\).

Let \(U\approx U'\) be an identity of \(A\) on at most \(k\) variables. Apply it to a polynomial equal to \(P\) in \(A\) whose summands all have proper support. The two sides of any identity of \(A\) have the same total letter content, as is seen by assigning \(4\) to one letter and \(0\) to the others. Fix one contextual contribution. Every image word available in \(U'\) thus occurs as a factor of a summand before replacement and has at most three distinct letters. The two exteriors together also have at most three. First choose one image word per variable and use it at every occurrence. The resulting summand contains at most \(3k+3<n\) letters and is absorbed by \(P\), so its support has size at most three. Change the choice at one occurrence. The support now has size at most six, still less than \(n\), and absorption again bounds it by three. Successive changes reach every independent choice of image words.

Now apply the displayed identity with fixed exteriors \(L,R\). For any words \(u,v\) in the images of \(x,y\), choose a word \(w\) in the image of \(t\). Choosing each of these words twice in the common term gives a summand \(Lu^2v^2w^2R\). Its support is proper and its length exceeds two, so it has the form \(a^i b c^j\). Every letter occurs an even number of times in \(u^2v^2w^2\). This factor misses the unique \(b\) and lies entirely in \(a^i\) or entirely in \(c^j\). In either case \(uv=vu\) as words. Thus \(LxyR\) and \(LyxR\) have the same expansions. Every expansion of the common term belongs to both sides, including those obtained by choosing different words at the two occurrences of a variable. At \((x,y,t)=(0,2,1)\) the two sides have values \(2,4\), so the subvariety is proper. Since \(W\) has full support, Lemma~\ref{lem:extension} proves the proposition.
\end{proof}

\section{A simple head and an alternating prefix}\label{sec:prefix}

\begin{proposition}\label{prop:prefix}
The identity \(J\) given by \(t^2+y\approx t^2+y^2\) defines a proper nonfinitely based subvariety of \(\V(\A{6203})\). Reversing words gives the corresponding conclusion for \(\A{6209}\).
\end{proposition}

Write \(A=\A{6203}\). We recall its absorption criterion \cite[Appendix~D.164]{W} and use a different critical family from the one in \cite[Appendix~D.163]{W}. In catalogue labels its addition and multiplication rows are
\[
\begin{array}{c|ccccc}
+&0&1&2&3&4\\\hline
0&0&0&0&4&4\\1&0&1&0&3&4\\2&0&0&2&4&4\\3&4&3&4&3&4\\4&4&4&4&4&4
\end{array}\qquad
\begin{array}{c|ccccc}
\cdot&0&1&2&3&4\\\hline
0&0&1&0&4&4\\1&1&1&1&1&1\\2&0&1&2&4&4\\3&4&4&3&4&4\\4&4&4&4&4&4
\end{array}
\]
Use the names \(E,N,L,s,\top\) for \(2,0,1,3,4\), respectively. Words entirely over \(E,N\) take the maximum for \(E<N\). At the first of \(L,s,\top\), the word has that value if the letter is \(L\) or \(\top\). A first \(s\) yields \(s\) exactly when it is initial and all subsequent values are \(E\). In all other cases of a first \(s\) the value is \(\top\). This follows by multiplying one further letter.

\begin{lemma}\label{lem:criterion}
Let \(Q\) be a polynomial, \(v\) a word. At the first occurrence of \(a\) in \(v\) let \(D_a\) be the set of earlier letters and let \(R_a\) be the union of the letters occurring after the head in all original \(a\)-headed words of \(Q\). The following three conditions characterize \(A\models v\absorb Q\).
\begin{enumerate}
\item Some word of \(Q\) has support contained in \(\supp(v)\).
\item At each first \(a\), some word of \(Q\) contains \(a\) and its prefix before its first \(a\) is supported in \(D_a\).
\item At each first \(a\) at least one of the four alternatives below holds.
\begin{enumerate}
\item \(a\in R_a\).
\item In some word of \(Q\) the first \(a\) is noninitial and its prefix is supported in \(D_a\cup R_a\).
\item Some word of \(Q\) is supported in \(D_a\cup R_a\).
\item \(a\) is the simple initial letter of \(v\) and its whole tail is supported in \(R_a\).
\end{enumerate}
\end{enumerate}
\end{lemma}
\begin{proof}
For the first condition assign \(E\) on the target support and \(L\) outside it. For the second put \(E\) on \(D_a\), \(\top\) on \(a\), and \(L\) elsewhere. When all four alternatives fail, put \(E\) on \(D_a\cup R_a\), \(s\) on \(a\), and \(L\) elsewhere. Then \(a\notin D_a\cup R_a\). Every upper word is \(s\) or \(L\), and \(v\) has value \(\top\). These assignments prove necessity.

For sufficiency the proper principal additive ideals are \(\{E\},\{L\},\{E,L,N\},\{L,s\}\). If all original words evaluate to \(E\), the second condition forces every target letter to be \(E\). An entirely neutral target, with letters in \(\{E,N\}\), uses its contained word to exclude the bounds \(L,s\). For a nonneutral target whose first nonneutral letter has value \(L\), the only problematic bound is \(E\), already handled. A first \(\top\) gives an original word of value \(\top\) by the second condition. For a first \(s\), this same witness gives \(s\) or \(\top\). Suppose that all upper words are at most \(s\). All letters of \(R_a\) must then be \(E\), and those of \(D_a\) are neutral. Alternative (a) would place an \(s\) in \(R_a\). Alternative (b) gives a word evaluating to \(\top\), and alternative (c) gives a neutral word outside the ideal of \(s\). In (d) the lower word has value \(s\), as required.
\end{proof}

\begin{proof}[Proof of Proposition~\ref{prop:prefix}]
Fix \(n\ge2\). All the letters \(h,x,t,z,f,d_1,\ldots,d_n,r_1,\ldots,r_n\) are distinct. Write \(D=d_1\cdots d_n,\ R=r_1\cdots r_n,\ B=r_1d_1\cdots r_nd_n\). Set
\begin{equation}\label{eq:critical}
\begin{gathered}
   H=hDf,\qquad H'=hzxf,\qquad X=xtR,\qquad V=Bx,\\
   P=H+H'+X+V,\qquad W=hDxf .
\end{gathered}
\end{equation}
Then \(A\models W\absorb P\). The word \(H\) gives the required support inclusion. The tails of \(H,H'\) jointly cover the simple initial \(h\)'s tail in \(W\). In \(H\), each \(d_i\) and the final \(f\) have noninitial witnesses with the required preceding letters. At \(x\), \(X\) supplies the ordinary witness and \(V\) the noninitial one, since its \(d_i\)'s were seen and its \(r_i\)'s are in \(R_x\).

\smallskip\noindent
\emph{The possible initial letters.}
An absorbed word uses only letters of \(P\). Its head must be \(h,x\), or \(r_1\), by the ordinary prefix witness. Their original tail sets are respectively
\begin{align*}
R_h&=\{d_1,\ldots,d_n,f,z,x\},&
R_x&=\{t,r_1,\ldots,r_n\},\\
R_{r_1}&=\{d_1,\ldots,d_n,r_2,\ldots,r_n,x\}.&&
\end{align*}
Each set omits its own head and contains no complete original support. At an initial \(a\) we have \(D_a=\varnothing\), so alternative (b) requires a noninitial first \(a\) with prefix supported in \(R_a\). For \(h\) there is no such occurrence. For \(x\) the prefixes in \(H',V\) use \(z\) or \(d_i\), and for \(r_1\) the prefix in \(X\) needs \(t\). Thus only (d) remains in each case. Every absorbed word starts with a letter occurring exactly once, and its tail lies in that head's displayed set.

\smallskip\noindent
\emph{The first \(x\).}
Let \(D_0=\{h,d_1,\ldots,d_n\}\). Call a word forbidden if it starts with a nonempty string on \(D_0\) immediately followed by \(x\). None of the four originals is forbidden and \(W\) is. Suppose an absorbed word has a noninitial first \(x\), with preceding prefix avoiding \(t,z,f\). At \(x\), alternative (a) fails, the complete-support alternative fails since every original needs \(f\) or \(x\), and (d) fails. Its noninitial witness must therefore be \(V\), since \(H'\) requires \(z\). Every \(d_i\) has already appeared. If the word is not forbidden, some \(r_i\) has also appeared. The ordinary witness at that letter must come from \(V\), so \(r_1\) occurs before \(x\).

At the first \(r_1\), its noninitial witness would require \(t\) from \(X\). The preceding letters together with \(R_{r_1}\) miss part of every original support, since \(H,H'\) need \(f\), \(X\) needs \(t\), and \(V\) needs \(r_1\) itself. Hence (d) forces \(r_1\) to be the simple head and excludes \(h\) from the word. Before the first \(x\), the ordinary \(d_i\)-witnesses cannot use \(H\), and the \(r_i\)-witnesses cannot use \(X\). The witnesses in \(V\) force the first occurrences to follow its order. Since \(d_n\) was seen, their sequence before \(x\) is exactly
\begin{equation}\label{eq:interleave}
                     r_1,d_1,\ldots,r_n,d_n .
\end{equation}
Previously seen letters can repeat.

\smallskip\noindent
\emph{A bounded-variable identity.}
Suppose a step using an identity of \(A\) on at most \(k\) variables introduces the first forbidden word. Fix the contribution and monomial producing it. Treating each nonempty exterior as a fresh variable gives a valid source absorption \(v\absorb Q\) on at most \(K=k+2\) letters. All expansions of \(Q\) are absorbed by \(P\) and avoid the forbidden prefix. In the chosen expansion of \(v\), let the first actual \(x\) come from an occurrence of a source letter \(a\). Let \(I\) consist of the letters preceding the \emph{first source occurrence} of \(a\). For each letter of \(I\) fix one image word over \(D_0\), as supplied by the chosen expansion.

Apply condition (2) of Lemma~\ref{lem:criterion} to \(v\absorb Q\) at \(a\). In the witness from \(Q\), use the fixed images for its prefix and the selected image at its first \(a\). If either that prefix or the part of the selected image preceding \(x\) were nonempty, the expansion would be forbidden. Thus the image starts with \(x\) and the witness starts with \(a\). In every \(a\)-headed word of \(Q\) choose this same head image. The restriction on simple heads shows that \emph{every} image word of each source letter in \(R_a\) is over \(\{t,r_1,\ldots,r_n\}\). Consequently \(a\notin R_a\) and \(I\cap R_a=\varnothing\).

At the first source \(a\), alternative (d) is impossible. The selected occurrence is noninitial because its image begins with the first \(x\) of a forbidden word. If \(a\) was the source head, it has therefore repeated. Alternative (c) also fails. A word of \(Q\) supported in \(I\cup R_a\) could be expanded into a word avoiding \(x,z,f\). Such a word contains no complete support of a summand of \(P\), contrary to condition (1). Alternative (b) therefore gives a word of \(Q\) with a nonempty prefix on \(I\cup R_a\) before its first \(a\).

In this witness choose a fixed \(D_0\)-word for each letter of \(I\), one fixed image for each letter of \(R_a\), and the selected \(x\)-initial image at the first \(a\). The resulting expansion of \(Q\) avoids \(z,f\) before its first \(x\). It also avoids \(t\) there, since a first \(t\) in an absorbed word requires the witness \(X\), with \(x\) before \(t\). This expansion avoids the forbidden prefix, so its first occurrences before \(x\) follow \eqref{eq:interleave}. Each fixed image in that prefix uses letters of only one of the two sets \(D_0,\{r_1,\ldots,r_n\}\). At its first use it can introduce at most one new letter, since successive first occurrences alternate between the sets. At every later use it introduces none. Thus \(2n\le K\), a contradiction for \(2n>k+2\).

\smallskip\noindent
\emph{The additional identity.}
At \((t,y)=(1,3)\) the two sides of \(J\) are \(3,4\), so the subvariety is proper. In a rewrite using \(J\) the common \(t^2\) forces \(L\) to be nonempty, since a uniform square image would otherwise repeat the initial letter. Evaluate \(uy^2\approx uy\), which holds by the table, with \(u\) the value of \(L\) and \(y\) the value of the entire polynomial image \(Y\). Each contextual contribution thus keeps its value in \(A\). We check the forbidden prefix with the two copies of \(Y\) chosen independently.

Fix nonempty \(L\) and an optional right exterior \(R'\). If \(L\) already leaves \(D_0\), the first such letter and its position determine the result. Otherwise \(L\) is a nonempty word on \(D_0\). Compare \(L Y R'\) and \(L Y Y R'\). If one of the two chosen image words leaves \(D_0\), retain the first one that does so. If both consist of \(D_0\) letters, retain either. Conversely, double the chosen single image word. Hence one side has a forbidden expansion precisely when the other does. This proves stability under \(J\) in both directions. The four original words avoid the prefix and \(W\) has it, so Lemma~\ref{lem:extension} proves the assertion. Word reversal proves it for the opposite algebra.
\end{proof}

\begin{proof}[Conclusion of Theorem~\ref{thm:classification}]
Of the \(25\) types in Table~\ref{tab:residual}, the linear and simple-initial-letter cases exclude \(12\) and \(6\), respectively. Propositions~\ref{prop:odd} and~\ref{prop:prefix} exclude \(1\) and \(2\) more. Together with Table~\ref{tab:reduction} this accounts for \(1{,}711+21=1{,}732\) of the \(1{,}736\) nonfinitely based types in \cite{W}. The remaining four are \(S,T,S\op,T\op\). By Proposition~\ref{prop:positive} and word reversal they generate the two distinct limit varieties stated in the theorem.
\end{proof}

\begin{corollary}
Up to multiplicative reversal there is exactly one limit variety generated by a single five-element additively idempotent semiring. In each orientation exactly one of its two five-element generators, up to isomorphism, is subdirectly irreducible. All four generators have the pentagon as their additive order. At order five, \(A\) generates a limit variety precisely when \(A\) or \(A\op\) meets the five tests of Theorem~\ref{thm:recognition}.
\end{corollary}
\begin{proof}
Apply Theorems~\ref{thm:classification} and~\ref{thm:recognition}, Proposition~\ref{prop:positive} and Table~\ref{tab:tables}.
\end{proof}

\section*{Data and verification}
The electronic supplement contains the \(15{,}751\) operation tables, the exclusion record for each nonfinitely based type, and the companion manuscript \cite{W} with its case register. It includes programs for the table enumeration in Theorem~\ref{thm:recognition}, the homomorphisms and congruences of Section~\ref{sec:generators}, and the finite witnesses in Table~\ref{tab:reduction}. One program reads the tests directly from \eqref{eq:failed} and \eqref{eq:held}.

There is an independent finite check of \(W\absorb P\) in \eqref{eq:critical} for every \(n\ge2\). Take all values of the triple \((D,R,B)\) at \(n=2\) and close this set under \((p,q,b)\mapsto(pd,qr,brd)\) for each appended pair \((d,r)\). By induction this gives exactly the realizable triples. There are \(28\) of them and \(700\) transitions. At each triple one checks the \(5^5\) assignments of \(h,x,t,z,f\). The obstruction to a finite deduction for this family is proved in Section~\ref{sec:prefix}.

\section*{Use of AI assistance}
OpenAI Codex assisted with drafting, checking mathematical arguments, and implementing the finite verifications. The authors reviewed and edited the manuscript and take full responsibility for its mathematical claims and final text.


\begin{thebibliography}{9}
\raggedright
\bibitem{EMR} J. Edwards, J. D. Mitchell and P. Ragavan,
\emph{Counting finite semirings}, \href{https://arxiv.org/abs/2507.03709v3}{arXiv:2507.03709v3} (2026).
\bibitem{MY} Q. Ma and M. Yue,
\emph{An additively idempotent semiring of least order generating a limit variety},
\href{https://arxiv.org/abs/2611.13944v1}{arXiv:2611.13944v1} (2026).
\bibitem{W} A. Wang, \emph{The finite basis problem for five-element additively idempotent semirings},
\href{https://arxiv.org/abs/2611.35396v1}{arXiv:2611.35396v1} (2026). The electronic supplement includes the manuscript, case register and November~22 catalogue.
\bibitem{LRY} S. Lyu, M. Ren and M. Yue,
\emph{A new limit variety of additively idempotent semirings},
\href{https://arxiv.org/abs/2604.18588v2}{arXiv:2604.18588v2} (2026).
\bibitem{SRG} X. Shao, M. Ren and Z. Gao,
\emph{A nonfinitely based additively idempotent semiring that is not strongly nonfinitely based and generates a limit variety},
\href{https://arxiv.org/abs/2609.09220v1}{arXiv:2609.09220v1} (2026).
\bibitem{RJZL} M. Ren, M. Jackson, X. Zhao and D. Lei,
\emph{Flat extensions of groups and limit varieties of additively idempotent semirings},
J. Algebra \textbf{623} (2023), 64--85.
\href{https://doi.org/10.1016/j.jalgebra.2023.01.027}{doi:10.1016/j.jalgebra.2023.01.027}.
\end{thebibliography}
\end{document}